\documentclass[reqno, 11pt]{amsart}
\usepackage[T1]{fontenc}
\usepackage[utf8]{inputenc}
\usepackage[english]{babel}
\usepackage{lmodern,microtype}
\usepackage[margin=28mm,headheight=14pt]{geometry}
\usepackage{amsmath,amssymb,amsthm,mathtools}
\usepackage{enumitem,fancyhdr}
\usepackage[hidelinks]{hyperref}

\newtheorem{theorem}{Theorem}[section]
\newtheorem{lemma}[theorem]{Lemma}
\theoremstyle{definition}
\newtheorem{definition}[theorem]{Definition}
\theoremstyle{remark}
\newtheorem{remark}[theorem]{Remark}
\numberwithin{equation}{section}
\newcommand{\N}{\mathbb N}
\newcommand{\R}{\mathbb R}
\newcommand{\C}{\mathcal C}
\newcommand{\M}{\mathcal M}
\newcommand{\Ddy}{\mathbb D}
\newcommand{\BP}{\operatorname{BP}}
\newcommand{\cl}{\operatorname{cl}}
\newcommand{\inte}{\operatorname{int}}
\newcommand{\Fin}{\operatorname{Fin}^{+}}
\newcommand{\catto}{\xrightarrow{\M}}
\newcommand{\ind}{\mathbf 1}
\newcommand{\conc}{\mathbin{{}^{\frown}}}
\newcommand{\restr}{\mathbin{\upharpoonright}}
\newcommand{\PiThree}{\boldsymbol{\Pi}^{0}_{3}}
\newcommand{\SigmaThree}{\boldsymbol{\Sigma}^{0}_{3}}
\setlist[itemize]{itemsep=5pt,topsep=5pt}
\author{Marek Balcerzak}
\address{Institute of Mathematics,
         Lodz University of Technology, al. Politechniki 8,
         93-590 \L\'od\'z,
          Poland}
         \email{marek.balcerzak@p.lodz.pl}
         
\author{Jacek Hejduk}
\address{Faculty of Mathematics and Computer Science,
         University of L\'od\'z, ul. Banacha 22,
         90-238 \L\'od\'z,
          Poland}
         \email{jacek.hejduk@wmii.uni.lodz.pl}
         
 \title{Borel complexity of category intensity operators}


\date{}
\begin{document}
\begin{abstract}
We prove the following parametric convergence theorem: for a sequence of nonnegative lower semicontinuous functions on a product $X\times Y$, where $Y$ is a second-countable Baire space, the set of parameters for which the sections converge to zero in category is $F_{\sigma\delta}$. This theorem yields an $F_{\sigma\delta}$ bound for the intensity operator on the real line and provides a general construction of category lower density operators on Polish groups. Another application deals with the Cantor group 
$(\C,\oplus)$. We define an intensity operator $\Theta$ on $\C$ with $F_{\sigma\delta}$ values. We show that $\Theta$ is different from the category density operator on $\C$ and that its measure counterpart coincides with the usual product-measure density operator. The latter identification follows from a comparison between Ces\`aro means and weighted tails of bounded nonnegative sequences.
\end{abstract}
%\noindent\textbf{Keywords.} Baire category; lower density operator; convergence in category; intensity point; Cantor space; Borel complexity.

%\noindent\textbf{Mathematics Subject Classification (2020).} Primary 03E15; Secondary 26A21, 28A05, 54H05.
\maketitle
\section{Introduction}
Lower density operators select representatives of equivalence classes of sets modulo a $\sigma$-ideal while preserving finite intersections. Their values need not have a simple description merely because the input sets are measurable or have the Baire property. Determining a uniform Borel bound therefore requires an analysis of the particular definition of density under consideration. Recently, some interesting results on this topic have been obtained. See \cite{AC}, \cite{Car}, \cite{BHW}, \cite{BW}.

It is well known that the values of the Lebesgue density operator for measurable subsets of the real line are $F_{\sigma\delta}$ sets. The same holds for the respective lower density operator in the Cantor space. Andretta and Camerlo \cite{AC} showed that a number of measurable subsets of the Cantor space have $\PiThree$-complete sets of measure density points. Carotenuto \cite{Car} proved that every symmetric Cantor subset of $\R$ with positive Lebesgue measure has a true $\PiThree$ set of measure density points. Some analogous work has been done for the Baire category notions. A notion of category density points for subsets of $\R$ with the Baire property was introduced by Wilczy\'nski in \cite{W82}. See also the related article \cite{PWW}.

Balcerzak, Hejduk and Wachowicz \cite{BHW} established the $F_{\sigma\delta}$ bound for category density operators on the real line $\R$ and in the Cantor space $\C$. The recent result by Kami\'nski and Swaczyna \cite{KS} states that several category density sets in $\C$ are $\PiThree$-complete, thereby solving Problem~1 of \cite{BHW}. Another problem \cite[Problem~3]{BHW} concerns the Borel character of the intensity operator and its Cantor-space analogue. Intensity points were introduced by Wilczy\'nski \cite{W19} as another Baire category analogue of density points for subsets of $\R$ with the Baire property. Balcerzak and Wilczy\'nski \cite[Theorem~4]{BW} subsequently proved that the real-line intensity operator has $F_{\sigma\delta\sigma\delta}$ values. We improve this result and define a Cantor-space intensity operator with analogous properties.

The central observation of this paper is a finite-choice characterization of convergence in category for lower semicontinuous functions. Within each basic open set, sufficiently late terms must be small on at least one member of a fixed finite family of smaller basic open sets. The family may depend on the required accuracy and on the original basic open set, but it does not depend on the index of the term. This makes the last union in the corresponding Borel formula finite and reduces the resulting upper bound to $F_{\sigma\delta}$.

We develop this observation in a parametric form and then apply it to sampling averages on Polish groups. This gives a common framework for the real-line intensity operator and the Cantor-space construction.

More precisely, our principal conclusions are as follows.
\begin{itemize}
\item Let $X,Y$ be topological spaces. If functions $f_n:X\times Y\to[0,\infty)$, $n\in\N$, are lower semicontinuous and $Y$ is a nonempty second-countable Baire space, then
\[\{x\in X:f_n(x,\cdot)\catto 0\}\]
is $F_{\sigma\delta}$ (Theorem~\ref{thm:parametric}).
\item The real-line intensity operator satisfies $\Phi_i(A)\in\PiThree(\R)$ for every $A\in\BP(\R)$ (Theorem~\ref{thm:real}). Thus the bound proved here is stronger than the bound in \cite{BW}.
\item There is a translation-invariant category lower density operator $\Theta$ on $\C$ with $\PiThree$ values, obtained from intensity averages (Theorem~\ref{thm:cantor}).
\item The operator $\Theta$ is different from the category density operator defined in \cite{BHW} (Theorem~\ref{thm:different}). Replacing category convergence by convergence in measure in its definition gives exactly the usual density operator for the fair product measure (Theorem~\ref{thm:measure}).
\end{itemize}

\section{Notation and category convergence}
We use $\N:=\{1,2,\ldots\}$. For a topological space $X$, let $\M(X)$ denote the $\sigma$-ideal of meager sets and let $\BP(X)$ denote the family of sets with the Baire property. A set is comeager if its complement is meager (that is, of the first category). A topological space is Baire if every countable intersection of dense open sets is dense.

For $A,B\subseteq X$, write $A\sim_{\M}B$ if the symmetric difference $A\mathbin{\triangle}B$ is in $\M(X)$. Every set with the Baire property has an open representative modulo meager sets.

\begin{definition}[cf.\ \cite{Oxtoby}]
Let $\mathcal I$ be a proper $\sigma$-ideal contained in a $\sigma$-algebra $\Sigma$ of subsets of $X$. A map $\Psi:\Sigma\to\Sigma$ is a lower density operator with respect to $\mathcal I$ if, for all $A,B\in\Sigma$,
\begin{align*}
\Psi(\varnothing)&=\varnothing,\qquad \Psi(X)=X,\\
A\mathbin{\triangle}B\in\mathcal I&\implies\Psi(A)=\Psi(B),\\
A\mathbin{\triangle}\Psi(A)&\in\mathcal I,\\
\Psi(A\cap B)&=\Psi(A)\cap\Psi(B).
\end{align*}
\end{definition}
The following definition was introduced in \cite{Wagner} as a counterpart of convergence in measure. For more information, see the monograph \cite{W26}.

\begin{definition}
A sequence of real-valued functions $u_n$ on a topological space $Y$ converges in category to $u$, written $u_n\catto u$, if every subsequence has a further subsequence converging pointwise to $u$ outside a meager subset of $Y$. The exceptional meager set may depend on the selected subsequence.
\end{definition}

Let us mention some useful properties. If $0\le u_n\le v_n$ and $v_n\catto 0$, then $u_n\catto 0$. If $u_n\catto 0$ and $v_n\catto 0$, with both sequences nonnegative, then $u_n+v_n\catto 0$ (indeed, from any subsequence first select one for $u_n$, and then one for $v_n$, and take the union of the two exceptional meager sets). Altering all the functions on one fixed meager set does not affect convergence in category.

In a metrizable space, $\PiThree$ denotes the class of $F_{\sigma\delta}$ sets and $\SigmaThree$ the class of $G_{\delta\sigma}$ sets. For a zero-dimensional Polish space $Z$ and a Polish space $X$, one uses continuous reducibility: $A\subseteq Z$ reduces to $B\subseteq X$ if $A=h^{-1}(B)$ for some continuous function $h:Z\to X$. A $\PiThree$ set is called $\PiThree$-complete if every $\PiThree$ subset of every zero-dimensional Polish space reduces to it. It is known that $\PiThree$-complete sets are not in $\SigmaThree$, that is, they are true $\PiThree$ sets. Standard background on these notions can be found in \cite{Kechris}.

\section{A parametric theorem on convergence in category}
Let $Y$ be a nonempty second-countable Baire space, and fix a countable base $\mathcal U$ consisting of nonempty open sets. For $U\in\mathcal U$ put
\[\mathcal U(U):=\{V\in\mathcal U:V\subseteq U\}.\]
For a family $\mathcal A$, let $\Fin(\mathcal A)$ be the set of its nonempty finite subfamilies.

\begin{lemma}[Finite-choice criterion]\label{lem:finite}
Let the functions $u_n:Y\to[0,\infty)$, $n\in\N$, be lower semicontinuous. Then $u_n\catto 0$ if and only if
\begin{equation}\label{eq:finite}
\begin{gathered}
\forall r\in\N\ \forall U\in\mathcal U\ \exists\mathcal V\in\Fin(\mathcal U(U))\ \exists N\in\N\\
\forall n\ge N\ \exists V\in\mathcal V\ \forall y\in V:\quad u_n(y)\le\frac1r.
\end{gathered}
\end{equation}
\end{lemma}
\begin{proof}
Suppose first that \eqref{eq:finite} fails. There are $r\in\N$ and $U\in\mathcal U$ such that, for every finite nonempty family $\mathcal V\subseteq\mathcal U(U)$ and every $N$, some $n\ge N$ satisfies
\[\forall V\in\mathcal V\ \exists y\in V:\quad u_n(y)>1/r.\]
Enumerate $\mathcal U(U)$ as $(V_j)_{j\in\N}$, repeating terms if this family is finite. Inductively choose $n_1<n_2<\cdots$ so that for each $j\in\N$,
\[H_{n_j}:=\{y\in Y:u_{n_j}(y)>1/r\}\]
intersects all sets $V_1,\ldots,V_j$. Each $H_{n_j}$ is open since $u_{n_j}$ is lower semicontinuous.

For every further subsequence $(n_{j_k})$ and every $K\in\N$, the set $U\cap\bigcup_{k\ge K}H_{n_{j_k}}$ is open and dense in $U$. Consequently
\[U\cap\bigcap_{K=1}^{\infty}\bigcup_{k\ge K}H_{n_{j_k}}\]
is a dense $G_\delta$ subset of $U$, and hence is comeager in $U$. At every point of this set, the selected functions exceed $1/r$ infinitely often. Since a nonempty open subspace of a Baire space is Baire, this set cannot be meager in $U$. Hence no such subsequence converges to zero outside a meager set in $Y$, contradicting $u_n\catto0$.

Conversely, assume \eqref{eq:finite} and start with an arbitrary infinite set $I_0\subseteq\N$ of indices. Enumerate all pairs $(r,U)$ in $\N\times\mathcal U$ as $(r_j,U_j)_{j\ge1}$. Suppose that $j\in\N$ and the infinite set $I_{j-1}\subseteq\N$ has been chosen. Apply \eqref{eq:finite} to $(r_j,U_j)$ in place of $(r,U)$. Then we obtain the respective family $\mathcal V_j$ and the respective integer $N_j$. Note that the set $J_j:=I_{j-1}\cap\{n:n\ge N_j\}$ is infinite. For each $V\in\mathcal V_j$ define
\[A_V:=\{n\in J_j:\forall y\in V\ u_n(y)\le1/r_j\}.\]
By \eqref{eq:finite} we have $J_j=\bigcup_{V\in\mathcal V_j}A_V$, so pick an infinite $A_{W_j}$ with $W_j\in\mathcal V_j$. Let $I_j:=A_{W_j}$. Then
\[I_j\subseteq I_{j-1},\quad\varnothing\ne W_j\subseteq U_j,\quad u_n(y)\le1/r_j\quad\text{for all }n\in I_j,\ y\in W_j.\]
We can successively choose indices $m_j\in I_j$ with $m_{j+1}>m_j$. Hence for each fixed $j$ and every $k\ge j$ we have
\[m_k\in I_k\subseteq I_j,\text{ hence }\quad u_{m_k}(y)\le1/r_j\text{ for each }y\in W_j.\]
For $r\in\N$ let
\[O_r:=\bigcup\{W_j:r_j=r\}.\]
This set is open and dense in $Y$, because for every $U\in\mathcal U$ one of the selected sets associated with $(r,U)$ is contained in $U$. If $y\in\bigcap_r O_r$, then for each $r$ the inequality $u_{m_k}(y)\le1/r$ holds for all sufficiently large $k$. Therefore $u_{m_k}(y)\to0$ on this comeager set. Since the initial subsequence was arbitrary, $u_n\catto0$.
\end{proof}

\begin{theorem}[Parametric category convergence]\label{thm:parametric}
Let $X$ be a topological space and $Y$ a second-countable Baire space. If $f_n:X\times Y\to[0,\infty)$, $n\in\N$, are lower semicontinuous, then
\[D:=\{x\in X:f_n(x,\cdot)\catto0\}\]
is an $F_{\sigma\delta}$ subset of $X$.
\end{theorem}
\begin{proof}
If $Y=\varnothing$, then $D=X$, so the assertion is immediate. Suppose that $Y\ne\varnothing$, and choose $\mathcal U$ as above. For $n,r\in\N$ and $V\in\mathcal U$ define
\[K_{n,r,V}:=\{x\in X:\forall y\in V,\ f_n(x,y)\le1/r\}.\]
For each fixed $y\in Y$, lower semicontinuity implies that $\{x\in X: f_n(x,y)\le1/r\}$ is closed. Intersecting these closed sets over $y\in V$ shows that $K_{n,r,V}$ is closed.

By Lemma~\ref{lem:finite},
\begin{equation}\label{eq:borel}
D=\bigcap_{\substack{r\in\N\\U\in\mathcal U}}
\ \bigcup_{\substack{\mathcal V\in\Fin(\mathcal U(U))\\N\in\N}}
\ \bigcap_{n\ge N}\ \bigcup_{V\in\mathcal V} K_{n,r,V}.
\end{equation}
The innermost union is finite, hence closed. The intersection over $n\ge N$ is closed as well. There are only countably many choices of $\mathcal V$ and $N$, so the next union is $F_\sigma$. The outer countable intersection is therefore $F_{\sigma\delta}$.
\end{proof}

\begin{remark}
The above proof uses lower semicontinuity of the $Y$-sections in Lemma~\ref{lem:finite}, and lower semicontinuity of the $X$-sections to make the sets $K_{n,r,V}$ closed. Thus separate lower semicontinuity of the functions $f_n$ is sufficient. The stronger joint lower semicontinuity is a convenient hypothesis in the applications below.
\end{remark}

\section{Intensity averages on Polish groups}
We now isolate the properties of the sampling maps needed for the intensity construction. This also gives a common proof of the lower density axioms in the real-line and Cantor-space cases.

\begin{theorem}[Sampling construction]\label{thm:sampling}
Let $H$ be a Polish topological group with identity $e$, and let $Y$ be a nonempty second-countable Baire space. Suppose continuous maps $\theta_j:Y\to H$, $j\in\N$, satisfy the following conditions:
\begin{enumerate}[label=(S\arabic*),leftmargin=2.7em]
\item $\theta_j^{-1}(M)\in\M(Y)$ for every $M\in\M(H)$ and every $j\in\N$;
\item for every neighborhood $W$ of $e$, one has $\theta_j(Y)\subseteq W$ for all sufficiently large $j\in\N$.
\end{enumerate}
For $A\in\BP(H)$ put
\begin{equation}\label{eq:sampling}
\Psi_\theta(A):=\left\{x\in H:\frac1n\sum_{j=1}^n\ind_A(x\theta_j(\cdot))\catto1\text{ on }Y\right\}
\end{equation}
(we use multiplicative notation for the group operation in $H$).
Then $\Psi_\theta$ is a lower density operator on $\BP(H)$ with respect to $\M(H)$, and every value is $F_{\sigma\delta}$. Furthermore,
\begin{equation}\label{eq:translation}
\Psi_\theta(hA)=h\Psi_\theta(A)\quad\text{for each }h\in H,
\end{equation}
and for every open $U\subseteq H$,
\begin{equation}\label{eq:open}
U\subseteq\Psi_\theta(U)\subseteq\cl U.
\end{equation}
\end{theorem}
\begin{proof}
For convenience write
\[d_n^A(x,t):=\frac1n\sum_{j=1}^n\ind_{H\setminus A}(x\theta_j(t))\]
for $A\in\BP(H)$, $(x,t)\in H\times Y$ and $n\in\N$. Then $x\in\Psi_\theta(A)$ is equivalent to $d_n^A(x,\cdot)\catto0$.

Let us show that $\Psi_\theta$ is a lower density operator on $\BP(H)$. If $A\mathbin{\triangle}B$ is meager, then, for each fixed $x\in H$, condition (S1) shows that
\[E_x:=\bigcup_{j=1}^\infty\theta_j^{-1}\bigl(x^{-1}(A\mathbin{\triangle}B)\bigr)\]
is meager in $Y$. Outside $E_x$ all the corresponding summands of $d_n^A(x,\cdot)$ and $d_n^B(x,\cdot)$ agree. Thus
\begin{equation}\label{eq:modmeager}
A\sim_{\M}B\implies\Psi_\theta(A)=\Psi_\theta(B)
\end{equation}
for any $A,B\in\BP(H)$.

The values of $\Psi_\theta$ at $H$ and $\varnothing$ follow from the constant sequences $1$ and $0$, since the nonempty Baire space $Y$ is not meager in itself. The monotonicity
\[A\subseteq B\implies\Psi_\theta(A)\subseteq\Psi_\theta(B)\]
of $\Psi_\theta$ follows directly from the monotonicity of the characteristic functions. Also, for all $(x,t)\in H\times Y$ and $n\in\N$,
\[0\le d_n^{A\cap B}(x,t)\le d_n^A(x,t)+d_n^B(x,t).\]
Hence the elementary properties of convergence in category give $\Psi_\theta(A)\cap\Psi_\theta(B)\subseteq\Psi_\theta(A\cap B)$, and the monotonicity of $\Psi_\theta$ gives the reverse inclusion.

Let $U$ be open and $x\in U$. Choose a neighborhood $W$ of $e$ with $xW\subseteq U$. By (S2), there is $J\in\N$ such that $x\theta_j(Y)\subseteq U$ for $j\ge J$. Consequently
\[0\le d_n^U(x,t)\le\frac{J-1}{n}\quad\text{for all }t\in Y,\ n\ge J.\]
Taking $n\to\infty$ we obtain $U\subseteq\Psi_\theta(U)$. The same argument for the open set $H\setminus\cl U$ shows that $H\setminus\cl U$ is contained in $\Psi_\theta(H\setminus\cl U)$. Note that $\Psi_\theta(U)\cap\Psi_\theta(H\setminus\cl U)=\varnothing$ because $\Psi_\theta$ preserves intersections. Thus $\Psi_\theta(U)$ is disjoint from $H\setminus\cl U$. Hence $\Psi_\theta(U)\subseteq\cl U$, which completes the proof of \eqref{eq:open}.

If $A\sim_{\M}U$ with $U$ open, then
\[A\mathbin{\triangle}\Psi_\theta(A)\subseteq
(A\mathbin{\triangle}U)\cup(U\mathbin{\triangle}\Psi_\theta(U))
\subseteq(A\mathbin{\triangle}U)\cup(\cl U\setminus U),\]
and this last union is meager.

It remains to verify the asserted Borel bound. Choose an open set $G$ with $G\sim_{\M}(H\setminus A)$. Then, using \eqref{eq:modmeager}, we get
\[x\in\Psi_\theta(A)\iff\frac1n\sum_{j=1}^n\ind_G(x\theta_j(\cdot))\catto0.\]
Each function $(x,t)\mapsto\ind_G(x\theta_j(t))$ is lower semicontinuous, because multiplication in $H$ and the maps $\theta_j$, $j\in\N$, are continuous and $G$ is open. Their finite nonnegative averages are also lower semicontinuous. Hence Theorem~\ref{thm:parametric} applies and proves the $F_{\sigma\delta}$ bound. In particular, all values of $\Psi_\theta$ belong to $\BP(H)$, as required in Definition~2.1.

Finally, we have $\ind_{hA}(x\theta_j(t))=\ind_A(h^{-1}x\theta_j(t))$ for $h,x\in H$ and $t\in Y$, which proves \eqref{eq:translation}.
\end{proof}

\subsection{The intensity operator on the real line}
For $j\in\N$ and $t\in(0,1)$ set
\begin{equation}\label{eq:alpha}
\alpha_j(t):=\frac1{j+1}+\frac{t}{j(j+1)}.
\end{equation}
Thus $\alpha_j$ maps $(0,1)$ affinely onto the interval
\begin{equation}\label{eq:Ij}
I_j:=(1/(j+1),1/j).
\end{equation}
For $A\in\BP(\R)$ define
\[a_n^{\pm}(A;x,t):=\frac1n\sum_{j=1}^n\ind_A(x\pm\alpha_j(t)).\]
In the terminology of \cite{W19,BW}, the sets of right-hand and left-hand intensity points are
\[\Phi_i^{\pm}(A)=\{x\in\R:a_n^{\pm}(A;x,\cdot)\catto1\},\qquad
\Phi_i(A)=\Phi_i^+(A)\cap\Phi_i^-(A).\]
This affine parametrization expresses the normalized restrictions of $A-x$ to the intervals $I_j$ and $-I_j$.

The following result improves Theorem~4 in \cite{BW}.
\begin{theorem}\label{thm:real}
For every $A\in\BP(\R)$, the sets $\Phi_i^+(A)$, $\Phi_i^-(A)$ and $\Phi_i(A)$ are $F_{\sigma\delta}$.
\end{theorem}
\begin{proof}
We apply Theorem~\ref{thm:sampling} to the additive group $\R$, with $Y:=(0,1)$ and $\theta_j^{\pm}:=\pm\alpha_j$. Each map is a homeomorphism onto an open interval. Hence preimages of meager sets are meager, so (S1) holds. Moreover, $|\theta_j^{\pm}(t)|<1/j$, uniformly in $t$, so the locality condition (S2) holds. Thus both one-sided values are $F_{\sigma\delta}$, and their intersection has the same complexity.

Equivalently, if $G$ is any open representative of $\R\setminus A$ modulo meager sets, the relevant lower semicontinuous functions are
\begin{equation}\label{eq:realfunctions}
f_n^{\pm}(x,t):=\frac1n\sum_{j=1}^n\ind_G(x\pm\alpha_j(t))\quad\text{for }n\in\N.
\end{equation}
Then the two applications of \eqref{eq:borel} give an explicit $F_{\sigma\delta}$ description of $\Phi_i(A)$.
\end{proof}

\section{An intensity operator in the Cantor space}
Recall that the Cantor space $\C:=\{0,1\}^{\N}$ consists of infinite zero-one sequences. Given $x\in\C$, by $x\restr n$ we denote the restriction of $x$ to the first $n$ terms. For finite sequences $s,t$ of zeros and ones let $s\conc t$ denote their concatenation, where the terms of $t$ follow the terms of $s$. On $\{0,1\}$ we consider the discrete topology and the fair-coin probability measure. The product topology makes $\C$ a Polish space whose basic clopen sets are of the form $[s]:=\{x\in\C:s\subseteq x\}$ for a finite zero-one sequence $s$. Let $\mu$ be the product probability measure on $\C$. Equip $\C$ with coordinatewise addition modulo $2$, denoted by $\oplus$. Then $(\C,\oplus)$ forms a Polish topological group with identity element $0^\infty:=(0,0,\ldots)$.

Define a continuous surjection $\beta:\C\to[0,1]$ by
\begin{equation}\label{eq:beta}
\beta(z):=\sum_{m=1}^\infty\frac{z_m}{2^m}.
\end{equation}
Let $\Ddy$ be the set of dyadic numbers in $[0,1]$, and set $\C_*:=\C\setminus\beta^{-1}(\Ddy)$. Then the restriction of $\beta$ to $\C_*$ is a homeomorphism from $\C_*$ onto $(0,1)\setminus\Ddy$. Indeed, every nondyadic number has a unique binary expansion; the inverse is continuous because a nondyadic point lies in the interior of the dyadic interval determining any prescribed finite prefix. Also, for any Borel set $B\subseteq[0,1]$, the measure $\mu(\beta^{-1}(B))$ coincides with the Lebesgue measure of $B$. In this sense, the map $\beta$ preserves measure.

We use the maps $\alpha_j$ from \eqref{eq:alpha}, and define the common parameter space
\begin{equation}\label{eq:Y}
Y:=(0,1)\setminus\bigcup_{j=1}^{\infty}\alpha_j^{-1}(\Ddy).
\end{equation}
Its complement in $(0,1)$ is countable. In fact,
$\bigcup_{j=1}^{\infty}\alpha_j^{-1}(\Ddy)=\Ddy\cap(0,1)$:
if $\alpha_j(t)\in\Ddy$, then $t=j(j+1)\alpha_j(t)-j$ is dyadic; conversely, $\alpha_1(t)=(1+t)/2$ is dyadic whenever $t$ is dyadic. Thus $Y=(0,1)\setminus\Ddy$ is a dense $G_\delta$ subset of $(0,1)$, is Polish and Baire in its relative topology, and has Lebesgue measure one. For $t\in Y$ define
\begin{equation}\label{eq:theta}
\theta_j(t):=(\beta|_{\C_*})^{-1}(\alpha_j(t))\quad\text{for each }j\in\N.
\end{equation}
The same parameter space $Y$ is used for every $j$. Note that $\beta(\theta_j(t))=\alpha_j(t)\in I_j$, where $I_j$ is given by \eqref{eq:Ij}.

For $j\in\N$ put
\begin{equation}\label{eq:Cj}
C_j:=\beta^{-1}(I_j).
\end{equation}
Then $\mu(C_j)=1/(j(j+1))$. By $0^m$ we denote the finite sequence with $m$ terms equal to zero.

\begin{lemma}\label{lem:theta}
Each map $\theta_j$, $j\in\N$, is a homeomorphism from $Y$ onto a dense co-countable $G_\delta$ subset of the open set $C_j$. Moreover,
\begin{align}
M\in\M(\C)&\implies\theta_j^{-1}(M)\in\M(Y),\label{eq:meagerpreimage}\\
\text{for every }m\in\N,\quad&\theta_j(Y)\subseteq[0^m]\quad\text{whenever }j\ge2^m.\label{eq:locality}
\end{align}
\end{lemma}
\begin{proof}
Fix $j\in\N$. Continuity of $\theta_j$ and the homeomorphism assertion onto the image follow from \eqref{eq:theta}. Let $D_j:=\theta_j(Y)$. We then have
\[C_j\setminus D_j\subseteq C_j\cap\beta^{-1}\bigl(\Ddy\cup\alpha_j((0,1)\setminus Y)\bigr).\]
Every fiber of $\beta$ has at most two points, so the set on the right side is countable. Thus $C_j\setminus D_j$ is countable. It follows that $D_j$ is $G_\delta$ in $C_j$ and dense there, since $C_j$ is an open subspace of Cantor space and has no isolated points.

If $M$ is meager in $\C$, then $M\cap C_j$ is meager in $C_j$. Since $D_j$ is dense in $C_j$, it follows that $M\cap D_j$ is meager in $D_j$. Using the homeomorphism $\theta_j:Y\to D_j$ we obtain \eqref{eq:meagerpreimage}.

Finally, for $j\ge2^m$ one has $\beta(\theta_j(t))<1/j\le2^{-m}$. A binary sequence with value strictly less than $2^{-m}$ has its first $m$ coordinates equal to zero. This proves \eqref{eq:locality}.
\end{proof}

\begin{definition}\label{def:cantor}
For $A\in\BP(\C)$ define its set of Cantor intensity points by
\begin{equation}\label{eq:Theta}
\Theta(A):=\left\{x\in\C:\frac1n\sum_{j=1}^n\ind_A(x\oplus\theta_j(\cdot))\catto1\text{ on }Y\right\}.
\end{equation}
\end{definition}

\begin{theorem}\label{thm:cantor}
The map $\Theta:\BP(\C)\to\BP(\C)$ is a lower density operator with respect to $\M(\C)$, all its values belong to $\PiThree(\C)$, and
\[\Theta(A\oplus z)=\Theta(A)\oplus z\quad\text{for each }z\in\C.\]
For every open $U\subseteq\C$ we have $U\subseteq\Theta(U)\subseteq\cl U$.
\end{theorem}
\begin{proof}
Lemma~\ref{lem:theta} verifies both assumptions of Theorem~\ref{thm:sampling} for $H=(\C,\oplus)$ and the maps in \eqref{eq:theta}. All conclusions follow from that theorem. In particular, if $G$ is an open representative of $\C\setminus A$ modulo meager sets, then
\[g_n(x,t):=\frac1n\sum_{j=1}^n\ind_G(x\oplus\theta_j(t))\quad\text{for }n\in\N\]
are lower semicontinuous maps on $\C\times Y$, and $\Theta(A)=\{x:g_n(x,\cdot)\catto0\}$.
\end{proof}

\section{Distinguishing two category operators in the Cantor space}
The category density operator $\Phi_{\M}$ in $\C$ was introduced and investigated in \cite{BHW}. We give an example which distinguishes it from the category intensity operator $\Theta$ in $\C$. This is an analogue of \cite[Theorem~8]{BW}, which concerns the real line.

\begin{theorem}\label{thm:different}
There exists a closed set $F\subseteq\C$ such that $0^\infty\in\Theta(F)\setminus\Phi_{\M}(F)$.
\end{theorem}
\begin{proof}
For $j\in\N$ consider the affine function $\alpha_j$ defined in \eqref{eq:alpha}, which maps $(0,1)$ onto $I_j=(1/(j+1),1/j)$. Let
\[J_j:=\alpha_j\left(\left(0,\frac1{j+1}\right)\right)
=\left(\frac1{j+1},\frac1{j+1}+\frac1{j(j+1)^2}\right).\]
Hence
\[J_j\subseteq I_j\qquad\text{and}\qquad\frac{|J_j|}{|I_j|}=\frac1{j+1}\longrightarrow0,\]
where $|I|$ stands for the length of an interval $I$. Recall that $Y=(0,1)\setminus\Ddy$ and, for each $j\in\N$, by \eqref{eq:theta} we have
\begin{equation}\label{eq:beta-theta}
\beta(\theta_j(t))=\alpha_j(t)\in I_j.
\end{equation}
Put
\[G:=\beta^{-1}\left(\bigcup_{j\in\N}J_j\right),\qquad F:=\C\setminus G.\]
Clearly, $G$ is open and $F$ is closed. To show that $0^\infty\in\Theta(F)$ we prove that
\begin{equation}\label{eq:counterconvergence}
\frac1n\sum_{j=1}^n\ind_G(\theta_j(\cdot))\catto0\quad\text{on }Y.
\end{equation}
Observe that for any $j\in\N$ and $t\in Y$,
\[\theta_j(t)\in G\iff\alpha_j(t)\in\bigcup_{k\in\N}J_k
\iff\alpha_j(t)\in J_j\iff t\in\left(0,\frac1{j+1}\right).\]
The first equivalence follows from \eqref{eq:beta-theta}. The second follows from $\alpha_j(t)\in I_j$ and $J_k\cap I_j=\varnothing$ for $k\ne j$. Hence
\begin{equation}\label{eq:indicator}
\ind_G(\theta_j(t))=\ind_{(0,1/(j+1))}(t).
\end{equation}
To obtain \eqref{eq:counterconvergence}, fix $t\in Y$. Since $1/(j+1)\to0$, we can pick $m(t)\in\N$ such that $1/(j+1)\le t$ for all $j\ge m(t)$. By \eqref{eq:indicator} we have $\ind_G(\theta_j(t))=0$ for all $j\ge m(t)$. Consequently,
\[0\le\frac1n\sum_{j=1}^n\ind_G(\theta_j(t))\le\frac{m(t)-1}{n}\longrightarrow0
\quad\text{as }n\to\infty.\]
This clearly implies \eqref{eq:counterconvergence}.

We now show that $0^\infty\notin\Phi_{\M}(F)$. According to \cite{BHW}, the condition $0^\infty\in\Phi_{\M}(F)$ means that
\begin{equation*}
\forall n\in\N\ \exists k\in\N\ \forall\ell>k\
\forall s\in\{0,1\}^n\ \exists v\in\{0,1\}^k\quad
[0^\ell\conc s\conc v]\cap\widetilde G=\varnothing,
\end{equation*}
where $\widetilde G$ is the unique regular open representative of $G$ modulo meager sets. Observe that $\widetilde G=\inte\cl G$ and $G\subseteq\widetilde G$. Thus it is enough to prove that
\begin{equation*}
\exists n\in\N \ \forall k\in\N\ \exists\ell>k\
\exists s\in\{0,1\}^n\ \forall v\in\{0,1\}^k\quad
[0^\ell\conc s\conc v]\cap G\ne\varnothing.
\end{equation*}
Let $n:=1$ and fix any $k\in\N$. Choose $s:=(1)$ and $\ell:=k+3$. For an arbitrary $v\in\{0,1\}^k$ put
\[P:=[0^\ell\conc(1)\conc v],\qquad Q:=\beta(P).\]
For a finite sequence $w\in\{0,1\}^m$, let $a_w:=\sum_{r=1}^m w_r2^{-r}$. Then
\[\beta([w])=[a_w,a_w+2^{-m}].\]
Consequently, $Q=[a,b]$, where
\[a=2^{-\ell-1}+\sum_{r=1}^k v_r2^{-(\ell+1+r)},\qquad
b=a+2^{-(\ell+k+1)}.\]
Since $P\subseteq[0^\ell\conc(1)]$, we have
\[Q\subseteq H_\ell:=[2^{-\ell-1},2^{-\ell}].\]
Moreover,
\begin{equation}\label{eq:Qlength}
|Q|=2^{-\ell-k-1}=2^{-2\ell+2}=4\cdot2^{-2\ell}.
\end{equation}
Consider the closures $\overline{I_j}$ of the pairwise disjoint intervals
\[I_j\quad\text{for }j=2^\ell,\ 2^\ell+1,\ldots,2^{\ell+1}-1.\]
These closed intervals cover $H_\ell$. Also, $|\overline{I_j}|=1/(j(j+1))\le2^{-2\ell}$. Let $\delta:=2^{-2\ell}$, so that $|Q|=4\delta$ by \eqref{eq:Qlength}.

At least one of these intervals $\overline{I_j}$ is contained in $Q$. Indeed, let $c$ be the midpoint of $Q$ and pick one of these $\overline{I_j}$ containing $c$. If $u\in\overline{I_j}$, then $|u-c|\le|\overline{I_j}|\le\delta$, whereas $c-a=b-c=2\delta$. Thus
\[\overline{I_j}\subseteq[c-\delta,c+\delta]\subseteq(a,b).\]
In particular, $J_j\subseteq Q$. Fix $u\in J_j$. Since $u\in Q=\beta(P)$, we have $u=\beta(z)$ for some $z\in P$. As $u\in J_j\subseteq\bigcup_{k\in\N}J_k$, we have $z\in G$. Consequently, $P\cap G\ne\varnothing$, as desired.
\end{proof}

\section{The measure counterpart}
We now show that replacing convergence in category by convergence in measure in Definition~\ref{def:cantor} yields the usual product-measure density operator in the Cantor space, which was extensively studied in \cite{AC}.

We retain the notation from Section~5, namely formulas \eqref{eq:beta}--\eqref{eq:Cj} for $\beta$, $Y$, $\theta_j$ and $C_j$. Let $\lambda$ denote Lebesgue measure restricted to $Y$; it is a probability measure because $\lambda(Y)=1$. For a set $A\subseteq\C$ measurable with respect to the completion of $\mu$, define
\begin{equation}\label{eq:Thetamu}
\Theta_\mu(A):=\left\{x\in\C:\frac1n\sum_{j=1}^n\ind_A(x\oplus\theta_j(\cdot))\longrightarrow1\text{ in }\lambda\text{-measure}\right\}.
\end{equation}
This is a direct measure-theoretic analogue of Definition~\ref{def:cantor}. Taking the complement of $A$, we can equivalently write
\begin{equation}\label{eq:Thetamucomplement}
\Theta_\mu(A)=\left\{x\in\C:\frac1n\sum_{j=1}^n\ind_{\C\setminus A}(x\oplus\theta_j(\cdot))\longrightarrow0\text{ in }\lambda\text{-measure}\right\}.
\end{equation}

\begin{lemma}[Ces\`aro means and weighted tails]\label{lem:cesaro}
For every sequence $(b_j)_{j\in\N}$ with terms in $[0,1]$ we have
\begin{equation}\label{eq:cesaro}
\frac1n\sum_{j=1}^n b_j\longrightarrow0
\iff n\sum_{j=n}^{\infty}\frac{b_j}{j(j+1)}\longrightarrow0
\qquad\text{as }n\to\infty.
\end{equation}
\end{lemma}
\begin{proof}
Put $S_k:=\sum_{i=1}^k b_i$ for $k\in\N$ and $S_0:=0$.

We first prove the forward implication. Let $n,k\in\N$, $n<k$. Using Abel's summation by parts, we obtain
\begin{align*}
\sum_{j=n}^k\frac{b_j}{j(j+1)}
&=\sum_{j=n}^k\frac{S_j-S_{j-1}}{j(j+1)}\\
&=\sum_{j=n}^k\frac{S_j}{j(j+1)}
-\sum_{j=n-1}^{k-1}\frac{S_j}{(j+1)(j+2)}\\
&=-\frac{S_{n-1}}{n(n+1)}+2\sum_{j=n}^{k-1}\frac{S_j}{j(j+1)(j+2)}
+\frac{S_k}{k(k+1)}.
\end{align*}
Since $S_k\le k$ for each $k\in\N$, we have $S_k/(k(k+1))\to0$. Taking $k\to\infty$ gives
\[\sum_{j=n}^{\infty}\frac{b_j}{j(j+1)}
=-\frac{S_{n-1}}{n(n+1)}+2\sum_{j=n}^{\infty}\frac{S_j}{j(j+1)(j+2)}.\]
Consequently,
\begin{equation}\label{eq:abel}
n\sum_{j=n}^{\infty}\frac{b_j}{j(j+1)}
=-\frac{S_{n-1}}{n+1}+2n\sum_{j=n}^{\infty}\frac{S_j}{j(j+1)(j+2)}.
\end{equation}
Assume that $S_j/j\to0$. Given $\varepsilon>0$, choose an integer $n_0\ge2$ such that $S_j/j<\varepsilon$ for all $j\ge n_0-1$. Then, for all $n\ge n_0$, we have $S_{n-1}/(n+1)<\varepsilon$ and $S_j/j<\varepsilon$ for all $j\ge n$. Estimating the absolute value of the right-hand side of \eqref{eq:abel}, we obtain
\[0\le n\sum_{j=n}^{\infty}\frac{b_j}{j(j+1)}
\le\varepsilon+2\varepsilon n\sum_{j=n}^{\infty}\frac1{(j+1)(j+2)}
=\varepsilon+2\varepsilon\frac n{n+1}<3\varepsilon.\]

Conversely, put $T_m:=m\sum_{j=m}^{\infty}b_j/(j(j+1))$ and assume $T_m\to0$. Fix $\delta\in(0,1)$ and let $m_n:=\lceil\delta n\rceil$ for $n\in\N$. Hence $\delta n\le m_n<\delta n+1<n+1$. Clearly, $m_n\to\infty$ as $n\to\infty$. Also,
\[\delta\le\frac{m_n}{n}<\delta+\frac1n.\]
Now we obtain
\begin{align*}
\frac{S_n}{n}
&\le\frac{m_n}{n}+\frac1n\sum_{j=m_n}^n b_j
\le\frac{m_n}{n}+\sum_{j=m_n}^n\frac{b_j}{j}\\
&\le\frac{m_n}{n}+(n+1)\sum_{j=m_n}^n\frac{b_j}{j(j+1)}\\
&\le\frac{m_n}{n}+\frac{n+1}{m_n}T_{m_n}
\le\delta+\frac1n+\left(\frac1\delta+\frac1{m_n}\right)T_{m_n}.
\end{align*}
Hence the upper limit of $S_n/n$ is at most $\delta$. Since $\delta$ is arbitrary, $S_n/n\to0$.
\end{proof}

\begin{theorem}\label{thm:measure}
For every $\mu$-measurable set $A\subseteq\C$,
\begin{equation}\label{eq:measure-density}
\Theta_\mu(A)=\left\{x\in\C:\lim_{m\to\infty}
\frac{\mu(A\cap[x\restr m])}{\mu([x\restr m])}=1\right\}.
\end{equation}
Thus the measure counterpart of the Cantor intensity operator is exactly the usual product-measure density operator.
\end{theorem}
\begin{proof}
Definition \eqref{eq:theta} of $\theta_j$, the measure-preserving property of $\beta$, and the affine change of variables in \eqref{eq:alpha} imply that for every Borel $B\subseteq\C$ and $j\in\N$ we have
\begin{equation}\label{eq:pushforward}
\lambda\{t\in Y:\theta_j(t)\in B\}=j(j+1)\mu(B\cap C_j).
\end{equation}
The countable sets removed in defining $Y$ and $\C_*$ have measure zero. Formula \eqref{eq:pushforward} also shows that preimages of $\mu$-null sets are $\lambda$-null, so it extends to the completed measure spaces.

Assume that $A\subseteq\C$ is $\mu$-measurable. To show \eqref{eq:measure-density}, fix $x\in\C$. We need to prove that
\begin{equation}\label{eq:measure-equiv}
x\in\Theta_\mu(A)\iff\lim_{m\to\infty}\frac{\mu(A\cap[x\restr m])}{\mu([x\restr m])}=1.
\end{equation}
We use \eqref{eq:Thetamucomplement} for the condition $x\in\Theta_\mu(A)$. The right-hand side of \eqref{eq:measure-equiv} can be written as
\[\lim_{m\to\infty}\frac{\mu((\C\setminus A)\cap[x\restr m])}{\mu([x\restr m])}=0.\]
Thus \eqref{eq:measure-equiv} is equivalent to
\begin{equation}\label{eq:measure-q}
q_n^x\longrightarrow0\text{ in }\lambda\text{-measure}
\iff\lim_{m\to\infty}\frac{\mu((\C\setminus A)\cap[x\restr m])}{\mu([x\restr m])}=0,
\end{equation}
where
\[q_n^x(t):=\frac1n\sum_{j=1}^n\ind_{\C\setminus A}(x\oplus\theta_j(t))\quad\text{for }t\in Y.\]
Notice that
\[\int_Y q_n^x\,d\lambda=\frac1n\sum_{j=1}^n\lambda\{t\in Y:x\oplus\theta_j(t)\in\C\setminus A\}\]
and
\[x\oplus\theta_j(t)\in\C\setminus A\iff\theta_j(t)\in(\C\setminus A)\oplus x.\]
Put
\[B:=(\C\setminus A)\oplus x,\qquad b_j:=j(j+1)\mu(B\cap C_j)\quad\text{for }j\in\N.\]
Then $0\le b_j\le1$, and \eqref{eq:pushforward} gives
\begin{equation}\label{eq:integral}
\int_Y q_n^x\,d\lambda=\frac1n\sum_{j=1}^n b_j.
\end{equation}
The convergence $q_n^x\to0$ in $\lambda$-measure is equivalent to $\int_Y q_n^x\,d\lambda\to0$ as $n\to\infty$. Indeed, given $\varepsilon>0$, one implication follows from Markov's inequality
\[\lambda\{q_n^x\ge\varepsilon\}\le\frac1\varepsilon\int_Y q_n^x\,d\lambda,\]
and the other follows from $\int_Y q_n^x\,d\lambda\le\varepsilon+\lambda\{q_n^x>\varepsilon\}$, since $0\le q_n^x\le1$ and $\lambda(Y)=1$. Thus, by \eqref{eq:integral} and Lemma~\ref{lem:cesaro}, we have
\begin{equation}\label{eq:tails}
\begin{aligned}
x\in\Theta_\mu(A)
&\iff n\sum_{j=n}^{\infty}\frac{b_j}{j(j+1)}\longrightarrow0\\
&\iff n\sum_{j=n}^{\infty}\mu(B\cap C_j)\longrightarrow0\\
&\iff n\mu\bigl(B\cap\beta^{-1}((0,1/n))\bigr)\longrightarrow0.
\end{aligned}
\end{equation}
The passage from the weighted sum to the sum of measures uses the definition of $b_j$. The last equivalence follows because the union of the pairwise disjoint sets $C_j$, $j\ge n$, agrees with $\beta^{-1}((0,1/n))$ apart from the preimages of the reciprocal endpoints. These omitted points form a countable null set.

When $n=2^m$, the set $\beta^{-1}((0,2^{-m}))$ differs from $[0^m]$ by a finite null set. Translation by $x$ preserves $\mu$, and $x\oplus[0^m]=[x\restr m]$. Hence
\begin{equation}\label{eq:dyadic}
2^m\mu\bigl(B\cap\beta^{-1}((0,2^{-m}))\bigr)
=\frac{\mu((\C\setminus A)\cap[x\restr m])}{\mu([x\restr m])}.
\end{equation}
Thus the last convergence in \eqref{eq:tails} implies convergence of \eqref{eq:dyadic} to zero. Conversely, if $2^m\le n<2^{m+1}$, monotonicity gives
\[n\mu\bigl(B\cap\beta^{-1}((0,1/n))\bigr)
\le2\cdot2^m\mu\bigl(B\cap\beta^{-1}((0,2^{-m}))\bigr).\]
Hence convergence along dyadic indices implies convergence along all indices. This proves \eqref{eq:measure-q}.
\end{proof}

%In a forthcoming paper we will show that the Borel bounds in Theorems~\ref{thm:real} and~\ref{thm:cantor} are optimal, since there are closed sets $P\subseteq\C$ and $F\subseteq\R$ such that $\Theta(P)$ and $\Phi_i(F)$ are $\PiThree$-complete sets.

\section*{Declaration of generative AI}
During the preparation of this paper, the authors used ChatGPT (OpenAI) as a supplementary tool to assist with mathematical reasoning, the exploration of proof strategies, and language editing. All mathematical arguments and results were independently verified by the authors, who take full responsibility for the content.

\end{document}